\documentclass[11pt,letterpaper]{article}
\usepackage[T1]{fontenc}
\usepackage[utf8]{inputenc}
\usepackage[margin=1.08in,top=1.01in,bottom=1.01in,headheight=15pt,
            headsep=17pt,footskip=26pt]{geometry}
\usepackage{amsmath,amsthm,amssymb}
\usepackage{newtxtext,newtxmath}
\usepackage{microtype,fancyhdr,titlesec}
\usepackage{tikz}
\usetikzlibrary{arrows.meta,decorations.markings,decorations.pathreplacing}
\usepackage[hidelinks,bookmarksnumbered]{hyperref}
\hypersetup{pdftitle={Hamiltonian graphs have linearly many cycle lengths},
  pdfauthor={Guantao Chen, Yanli Hao, and Songling Shan},
  pdfkeywords={Hamiltonian graph, cycle spectrum, path lengths, minimum degree, sumsets}}
\titleformat{\section}{\large\bfseries}{\thesection\enspace\textbar}{0.6em}{}
\titleformat{\subsection}{\normalsize\bfseries}{\thesubsection}{0.65em}{}
\titlespacing*{\section}{0pt}{2.2ex plus .5ex minus .2ex}{1.2ex}
\titlespacing*{\subsection}{0pt}{1.9ex plus .3ex minus .2ex}{.8ex}
\titleformat{\subsubsection}{\normalsize\bfseries\filcenter}{}{0pt}{}
\titlespacing*{\subsubsection}{0pt}{1.9ex plus .3ex minus .2ex}{.8ex}
\newtheorem{theorem}{Theorem}[section]
\newtheorem{lemma}[theorem]{Lemma}
\newtheorem{claim}{Claim}[section]
\theoremstyle{definition}
\newtheorem*{remark}{Remark}
\theoremstyle{plain}
\definecolor{ofInk}{RGB}{35,39,43}
\definecolor{ofRed}{RGB}{177,48,58}
\definecolor{ofBlue}{RGB}{43,91,151}
\definecolor{ofRegionFill}{RGB}{244,247,250}
\definecolor{ofRegionBorder}{RGB}{151,165,179}
\tikzset{
  of diagram/.style={x=1cm,y=1cm,font=\small,
    line cap=round,line join=round,
    every node/.style={text=ofInk,inner sep=2pt,outer sep=0pt}},
  of vertex/.style={circle,draw=none,fill=ofInk,
    inner sep=0pt,minimum size=3.6pt,outer sep=0pt,label distance=2pt},
  of edge/.style={draw=ofInk,line width=.8pt},
  of red/.style={of edge,draw=ofRed,line width=1.1pt},
  of blue/.style={of edge,draw=ofBlue,line width=1.1pt,
    dash pattern=on 3pt off 2pt},
  of thin/.style={draw=ofRegionBorder,line width=.6pt},
  of gap/.style={preaction={draw=white,line width=3.4pt,solid}},
  of region/.style={draw=ofRegionBorder,fill=ofRegionFill,
    line width=.55pt,rounded corners=3pt},
  of panel/.style={font=\small,inner sep=0pt},
  of forward/.style={postaction={decorate,decoration={markings,
    mark=at position #1 with {\arrow{Stealth[length=5pt,width=4.4pt]}}}}},
  of forward/.default=.56,
  of arrow/.style={of edge,line width=.65pt,
    -{Stealth[length=4.5pt,width=4pt]}}
}
\newcommand{\LL}{\mathcal L}
\newcommand{\CC}{\mathcal C}
\newcommand{\SSav}{\mathcal S}
\newcommand{\Z}{\mathbb Z}
\newcommand{\first}[1]{#1^{-}}
\newcommand{\last}[1]{#1^{+}}
\newcommand{\doi}[2]{\href{https://doi.org/#1}{\emph{#2}}}

\begin{document}
\thispagestyle{plain}
\noindent{\small\bfseries\scshape Research article}\par
\vspace{.65em}
{\raggedright\LARGE\bfseries
\noindent Hamiltonian graphs have linearly many cycle lengths\par}
\vspace{.8em}
{\large\noindent Guantao Chen\textsuperscript{1}\quad
Yanli Hao\textsuperscript{2}\quad Songling Shan\textsuperscript{3}\par}
\vspace{.4em}
{\small\raggedright
\noindent\textsuperscript{1}Department of Mathematics and Statistics, Georgia State University, Atlanta, Georgia, USA\\
\textsuperscript{2}School of Mathematics, Georgia Institute of Technology, Atlanta, Georgia, USA\\
\textsuperscript{3}Department of Mathematics and Statistics, Auburn University, Auburn, Alabama, USA. Partially supported by NSF grant \mbox{DMS-2451895}.\par}
\medskip
\hrule
\medskip
\noindent\textbf{Abstract}\enspace
Jacobson and Lehel conjectured that, for each fixed $k\ge3$, the number of
cycle lengths in a $k$-regular Hamiltonian graph is at least linear in its
order. Verstra\"ete conjectured that the same holds for every Hamiltonian
graph of minimum degree at least three. We prove both statements in a stronger
form. If $G$ is a Hamiltonian graph of order $n$ and minimum degree at least
three, then every edge of $G$ lies on cycles of at least $1+10^{-13}n$
distinct lengths. Equivalently, the paths of length at least two between any
two distinct vertices of $G$ have at least $1+10^{-13}n$ distinct lengths. The
main tool is a bound for a path $P$ with a set $F$ of chords: the paths in
$P+F$ between the ends of $P$ have at least $1+10^{-12}|V(F)|$ distinct
lengths, where $V(F)$ is the set of vertices incident with a chord in $F$. The
proof uses Kneser's theorem and the Pl\"unnecke--Ruzsa inequality.
\par\medskip
{\small\noindent\textbf{Keywords}\enspace
Hamiltonian graph, cycle spectrum, path lengths, minimum degree, sumsets\par
\par}
\medskip
\hrule

\section{Introduction}\label{sec:intro}

The \emph{cycle spectrum} $\CC(G)$ of a graph $G$ is the set of lengths of
its cycles, where the length of a path or a cycle is its number of edges.
We study how small the cycle spectrum of a Hamiltonian graph can be when every
vertex has degree at least three. All graphs in this paper are finite and
simple.

At the 1999 conference \emph{Paul Erd\H{o}s and His Mathematics},
Jacobson and Lehel asked how small $|\CC(G)|$ can be for a $k$-regular
Hamiltonian graph $G$ of order $n$, particularly when $k=3$
\cite[p.~870]{MPRRW}. Buci\'c, Gishboliner, and Sudakov~\cite{BGS}
credit them with the conjecture that $|\CC(G)|=\Omega(n)$ for each
fixed $k\ge3$. In 2016 Verstra\"ete~\cite[Conjecture XII]{V} proposed a
lower bound on $|\CC(G)|$ in terms of the circumference of $G$ and singled
out its Hamiltonian case, which states that every Hamiltonian graph of
order $n$ and minimum degree at least three has $\Omega(n)$ cycle lengths;
see also~\cite[Conjecture 4.2]{GKN} and~\cite[Conjecture 1.1]{BGS}. This
case contains the conjecture of Jacobson and Lehel.

Several lower bounds of order $\sqrt n$ are known. At the 2002 SIAM Conference
on Discrete Mathematics, Jacobson announced joint work with Gould and Pfender
which shows that $|\CC(G)|\ge c_k\sqrt n$ for every $k$-regular Hamiltonian
graph $G$ of order $n$, where $k\ge3$ and $c_k>0$ depends only on $k$. Similar
bounds were obtained independently by others~\cite[p.~870]{MPRRW}. For a
Hamiltonian graph $G$ with $n$ vertices and $n+p$ edges, Milans~\cite{Milans}
reported in 2008 the lower bound $\sqrt{p/3}$, obtained with Rautenbach,
Regen, and West. For $p\ge1$, the published theorem of Milans, Pfender,
Rautenbach, Regen, and West~\cite[Theorem 6]{MPRRW} gives
\[
             |\CC(G)|>\sqrt p-\tfrac12\ln p-1 .
\]
If the minimum degree $\delta(G)$ is at least three, then $p\ge n/2$, and this
theorem also gives a lower bound of order $\sqrt n$.

In 2022 Buci\'c, Gishboliner, and Sudakov~\cite[Theorem 1.1]{BGS} improved the
general bound of order $\sqrt n$ to $|\CC(G)|\ge n^{1-o(1)}$ for every
Hamiltonian graph $G$ of order $n$ with $\delta(G)\ge3$.

For some classes of cubic Hamiltonian graphs, linear lower bounds are known.
Let $S_{a,b,c}$ be the tree obtained from the claw $K_{1,3}$ by replacing its
three edges with paths of lengths $a$, $b$, and $c$. M\"uttel, Rautenbach,
Regen, and Sasse~\cite{MRRS} proved that, for each fixed $a$, every cubic
Hamiltonian graph $G$ of order $n$ without an induced copy of $S_{2,2,a}$
satisfies $|\CC(G)|=\Omega(n)$. They proved the same for $S_{a,a,a}$ in place
of $S_{2,2,a}$ if, in addition, $G$ has a Hamilton cycle $C$ such that the
ends of every edge in $E(G)\setminus E(C)$ have distance greater than $2a$ on
$C$; see also~\cite[Theorems 2.5 and 2.6]{Muettel}.

In this paper, we prove a linear lower bound for every Hamiltonian graph of
minimum degree at least three, even if we count only the lengths of cycles
that contain a prescribed edge. For an edge $e$ of $G$, let $\CC_e(G)$ be the
set of lengths of the cycles of $G$ that contain $e$.

\begin{theorem}\label{thm:cycle}
Let $G$ be a Hamiltonian graph of order $n$ with $\delta(G)\ge3$.
Then for every edge $e\in E(G)$,
\[
                         |\CC_e(G)|\ge 1+10^{-13}n .
\]
\end{theorem}

Since $\CC_e(G)\subseteq\CC(G)$, Theorem~\ref{thm:cycle} confirms the
conjecture of Jacobson and Lehel and the Hamiltonian case of the conjecture of
Verstra\"ete. The theorem also applies to edges that lie on no Hamilton cycle
of $G$.

\begin{remark}
The coefficient $10^{-13}$ in Theorem~\ref{thm:cycle} cannot be replaced by a
number larger than $1/6$. This follows from a construction of Jacobson and
Lehel~\cite[Example 1]{MPRRW}. Take $t\ge2$ disjoint copies of $K_{3,3}$. For
each $i$, delete an edge $a_ib_i$ from the $i$th copy and add the edge
$b_ia_{i+1}$, where the indices are taken modulo $t$. The resulting graph $G$
of order $n=6t$ is cubic and Hamiltonian. A cycle that contains one of the $t$
added edges contains all of them. In the $i$th copy, it contains a path with
ends $a_i$ and $b_i$. This path has length three or five, and its length can be
chosen independently in different copies. Hence every added edge $e$ satisfies
\[
                  \CC_e(G)=\{4t,4t+2,\ldots,6t\},
\]
and $|\CC_e(G)|=t+1=1+n/6$. It would be interesting to determine the largest
constant $c$ such that $|\CC_e(G)|\ge(c-o(1))n$ as $n\to\infty$ for all $G$
and $e$ as in Theorem~\ref{thm:cycle}. This question is already interesting
for cubic graphs.
\end{remark}

In the proof of Theorem~\ref{thm:cycle}, we work with paths between two
prescribed vertices instead of cycles through a prescribed edge. A
\emph{$uv$-path} is a path with ends $u$ and $v$. For a graph $H$ and vertices
$u,v\in V(H)$, let $\LL_H(u,v)$ be the set of lengths of the $uv$-paths in
$H$. Let $G-uv$ be the graph obtained from $G$ by deleting the edge $uv$ if
$u$ and $v$ are adjacent, and let $G-uv=G$ otherwise.

\begin{theorem}\label{thm:vertices}
Let $G$ be a Hamiltonian graph of order $n$ with $\delta(G)\ge3$. Then
for any two distinct vertices $u$ and $v$ of $G$,
\[
                     |\LL_{G-uv}(u,v)|\ge 1+10^{-13}n .
\]
\end{theorem}

The two theorems are equivalent. If $uv\in E(G)$, then
$\CC_{uv}(G)=\{1+\ell:\ell\in\LL_{G-uv}(u,v)\}$, so the two bounds
coincide. If $uv\notin E(G)$, then Theorem~\ref{thm:vertices} for $u$ and
$v$ follows from Theorem~\ref{thm:cycle} applied to the edge $uv$ of
$G+uv$, which is also a Hamiltonian graph of order $n$ and minimum degree
at least three.

Suppose that $uv$ is an edge of a Hamilton cycle $C$ of $G$. Then $G-uv$
consists of the path $C-uv$ and edges that join two vertices of this path.
This leads to our main tool, a result on paths with chords. A \emph{chord} of
a path $P$ is an edge that joins two vertices of $P$ and does not belong to
$P$. For a set $F$ of chords of $P$, let $P+F$ be the graph obtained from $P$
by adding the chords in $F$, and let $V(F)$ be the set of vertices incident
with a chord in $F$. The \emph{span} of a chord is the distance between its
ends on $P$.

Faudree, Flandrin, Jacobson, Lehel, and Schelp~\cite[Lemma 3]{FFJLS} proved
that if all chords in $F$ have the same span, then the paths in $P+F$ between
the ends of $P$ have $\Omega(|F|)$ distinct lengths. This yields a bound of
order $\sqrt{|F|}$ for arbitrary spans. Indeed, if the chords in $F$ have at
least $\sqrt{|F|}$ distinct spans, then the paths that use a single chord
already have that many lengths. Otherwise, at least $\sqrt{|F|}$ of the chords
have the same span, and the quoted lemma applies to them. We prove a linear
bound in terms of $|V(F)|$ with no restriction on the spans.

\begin{theorem}\label{thm:path}
Let $P$ be a path with ends $u$ and $v$, and let $F$ be a set of chords of
$P$. Then
\[
                      |\LL_{P+F}(u,v)|\ge 1+10^{-12}|V(F)|.
\]
\end{theorem}

The number $|V(F)|$ cannot be replaced by $|F|$ in such a linear bound, because
the paths in $P+F$ between the ends of $P$ have at most $|V(P)|-1$ distinct
lengths, whereas $|F|$ can be quadratic in $|V(P)|$.

Theorem~\ref{thm:path} also applies to a graph with a Hamilton path $P$ in
which linearly many vertices have degree at least three, and it gives linearly
many lengths of paths between the ends of $P$. Buci\'c, Gishboliner, and
Sudakov~\cite[Section 5]{BGS} noted that a suitable statement about the
distribution of these lengths would imply the Hamiltonian case of the
conjecture of Verstra\"ete.

Our proof of Theorem~\ref{thm:vertices} does not need information on this
distribution. If $uv$ is an edge of a Hamilton cycle $C$ of $G$, as above,
then Theorem~\ref{thm:path} with $P=C-uv$ and $F=E(G)\setminus E(C)$ yields
the bound of Theorem~\ref{thm:vertices} for $u$ and $v$, because $V(F)=V(G)$
by the condition $\delta(G)\ge3$. For any other pair of vertices, we also need
Lemma~\ref{lem:two} below, which concerns two disjoint paths joined by many
edges. This lemma is also the main step in the proof of
Theorem~\ref{thm:path}.

\subsection{Notation}\label{sec:notation}

For a path or a cycle $R$, let $e(R)$ be its length. A path may consist of a
single vertex, which is then its only end. As for paths, let $G+F$ be the
graph obtained from a graph $G$ by adding the edges in a set $F$.

If we join paths in disjoint parts of a graph, then their lengths add up, so
we work with sums of sets of integers. For nonempty finite subsets $A$ and $B$
of an abelian group, the \emph{sumset} of $A$ and $B$ is $A+B=\{a+b:a\in A,\
b\in B\}$, and we let $A-B=\{a-b:a\in A,\ b\in B\}$. We write
$\sum_{h=1}^tA_h$ for $A_1+\cdots+A_t$, and the empty sum of sets is $\{0\}$.
A \emph{translate} of $A$ is a set of the form $\{a+z:a\in A\}$, where $z$ is
a fixed element of the group.

\subsection{Organization of the remainder of the paper}

Since Theorems~\ref{thm:cycle} and~\ref{thm:vertices} are equivalent, it
remains to prove Theorems~\ref{thm:vertices} and~\ref{thm:path}. In
Section~\ref{sec:cut} we state the result on two disjoint paths as
Lemma~\ref{lem:two} and deduce both theorems from it. For
Theorem~\ref{thm:path} we also use Kneser's theorem and a second result on
paths with chords, Lemma~\ref{lem:divisor}, which we prove there. In
Section~\ref{sec:two} we prove Lemma~\ref{lem:two}. We select sets of edges
that occur in the same order on both paths, construct paths through these
sets, and bound the number of their lengths from below by the
Pl\"unnecke--Ruzsa inequality.

\section[Proofs of Theorems~\ref*{thm:vertices} and~\ref*{thm:path}]{Proofs of Theorems~\ref{thm:vertices} and~\ref{thm:path}}\label{sec:cut}

We first state Lemma~\ref{lem:two}, on which both proofs rest, and we prove
Lemma~\ref{lem:divisor}, which we need for Theorem~\ref{thm:path}. We then
deduce Theorem~\ref{thm:vertices} from Lemma~\ref{lem:two} and
Theorem~\ref{thm:path}, and finally we prove Theorem~\ref{thm:path}.

\subsection{Two lemmas}

The first lemma concerns two disjoint paths joined by many edges. We will
apply it to two parts of a Hamilton cycle and to the two halves of a path.

\begin{lemma}\label{lem:two}
Let $X$ and $Y$ be disjoint paths, let $x$ be an end of $X$, and let $y$ be
an end of $Y$. Let $F$ be a set of $m\ge1$ edges, each joining a vertex of
$X$ to a vertex of $Y$, such that no two edges in $F$ have the same end on
$X$. Then the graph $H=(X\cup Y)+F$ satisfies
\[
                          |\LL_H(x,y)|\ge 10^{-10}m .
\]
\end{lemma}

The ends on $Y$ need not be distinct. We prove Lemma~\ref{lem:two} in
Section~\ref{sec:two} without using the results of this section.

The second lemma concerns a path with chords. In this setting, we count the
edges by which a path is shorter than the given one. Let $P$ be a path with
ends $u$ and $v$, and let $F$ be a set of chords of $P$. A $uv$-path of length
$\ell$ in $P+F$ \emph{saves} $e(P)-\ell$ edges. The set of these
\emph{savings} is
\[
       \SSav(P,F)=\{e(P)-\ell:\ell\in\LL_{P+F}(u,v)\}.
\]
Thus $|\SSav(P,F)|=|\LL_{P+F}(u,v)|$. Since $P$ itself is a $uv$-path and no
path in $P+F$ is longer than $P$, the set $\SSav(P,F)$ contains zero and
consists of nonnegative integers. In the proof of Theorem~\ref{thm:path}, we
cut $P$ into two halves and add the savings on the two halves. In one case,
all savings on one half have a common divisor $g$. The following lemma then
bounds the number of vertices incident with the chords in this half in terms
of $g$ and the largest saving.

\begin{lemma}\label{lem:divisor}
Let $P$ be a path, and let $F$ be a set of chords of $P$. If a positive
integer $g$ divides every element of $\SSav(P,F)$ and $D=\max\SSav(P,F)$,
then $|V(F)|\le14D/g$.
\end{lemma}

\begin{proof}
We view chords as intervals, and we bound $|V(F)|$ by comparing it with the
number of edges that a path with several chords saves. We treat the cases
$g\le2$ and $g\ge3$ separately.

Let $P=v_0v_1\cdots v_N$. We identify a chord $v_av_b$, where $a<b$, with the
real interval $[a,b]$, whose interior is the open interval $(a,b)$. Its span
is $b-a\ge2$, and the path that uses only this chord saves $b-a-1$ edges. We
call $b-a-1$ the saving of the chord. Chords whose intervals have pairwise
disjoint interiors can be used in the same path, so the sum of their savings
is at most $D$.

Suppose first that $g\le2$. We choose disjoint intervals greedily. In each
step, we choose a longest remaining interval $[a,b]$ and discard it together
with all remaining intervals that meet it. Each discarded interval has span at
most $b-a$ and meets $[a,b]$, so both of its ends lie in $[2a-b,2b-a]$. Since
$b-a\ge2$, this interval contains $3(b-a)+1\le7(b-a-1)$ integers. Hence the
chords discarded in this step have at most $7(b-a-1)$ ends, which is seven
times the saving of the chosen chord. The chosen intervals are pairwise
disjoint, so the savings of the chosen chords sum to at most $D$. By summing
over all steps, we obtain $|V(F)|\le7D\le14D/g$.

Suppose now that $g\ge3$. Two chords $v_av_b$ and $v_{a'}v_{b'}$ \emph{cross}
if $a<a'<b<b'$ or $a'<a<b'<b$. We first show that the ends of crossing chords
satisfy a congruence, and we use it to divide $F$ into three classes without
crossing chords. Next we bound the size of each class.

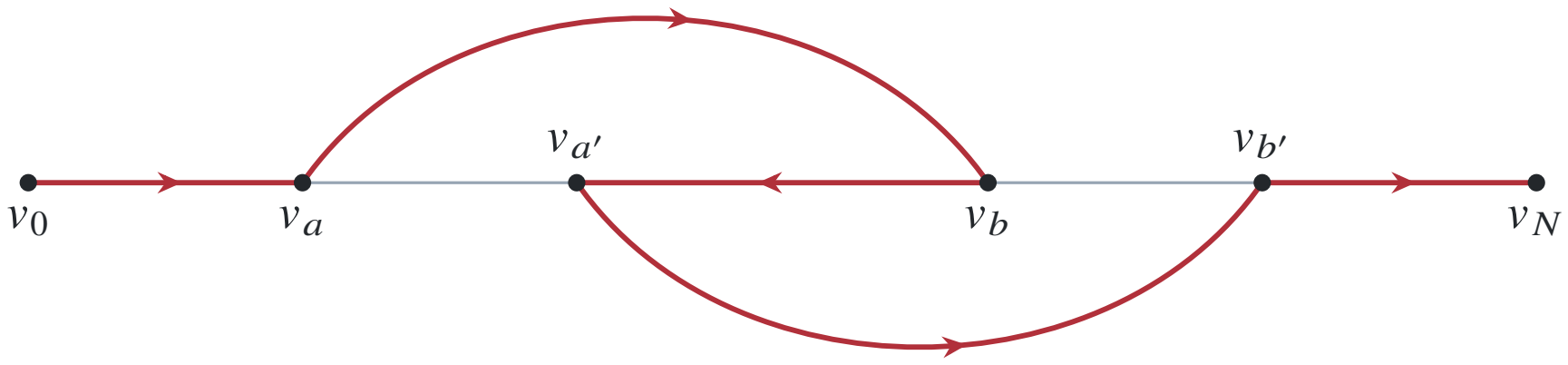
\begin{figure}[!htbp]
\centering
\begin{tikzpicture}[of diagram]
  \coordinate (0) at (0,0); \coordinate (a) at (2,0); \coordinate (a1) at (4,0);
  \coordinate (b) at (7,0); \coordinate (b1) at (9,0); \coordinate (N) at (11,0);
  \draw[of thin] (0)--(N);
  \draw[of red,of forward] (0)--(a);
  \draw[of red,of forward] (a) to[out=55,in=125] (b);
  \draw[of red,of forward] (b)--(a1);
  \draw[of red,of forward] (a1) to[out=-55,in=-125] (b1);
  \draw[of red,of forward] (b1)--(N);
  \foreach \p in {0,a,a1,b,b1,N} \node[of vertex] at (\p) {};
  \node[below=3pt] at (0) {$v_0$}; \node[below=3pt] at (a) {$v_a$};
  \node[above=3pt] at (a1) {$v_{a'}$}; \node[below=3pt] at (b) {$v_b$};
  \node[above=3pt] at (b1) {$v_{b'}$}; \node[below=3pt] at (N) {$v_N$};
\end{tikzpicture}
\caption{Two crossing chords $v_av_b$ and $v_{a'}v_{b'}$.
The solid red path uses both chords and follows $P$ backwards from $v_b$ to
$v_{a'}$. It omits the two thin gray subpaths of~$P$.}
\label{fig:cross}
\end{figure}

Let $v_av_b$ and $v_{a'}v_{b'}$ be two crossing chords, where $a<a'<b<b'$.
Consider the path in Figure~\ref{fig:cross}, which follows $P$ from $v_0$ to
$v_a$, uses the chord $v_av_b$, follows $P$ backwards from $v_b$ to $v_{a'}$,
uses the chord $v_{a'}v_{b'}$, and follows $P$ from $v_{b'}$ to $v_N$. Between
$v_a$ and $v_{b'}$ it has $(b-a')+2$ edges instead of $b'-a$, so it saves
\[
 (b'-a)-(b-a')-2=(b-a-1)+(b'-a'-1)-2(b-a')
\]
edges. Since $g$ divides this saving as well as the savings $b-a-1$ and
$b'-a'-1$ of the two chords, it divides $2(b-a')$. Let
$g'=g/\gcd(g,2)$. Then $g'\ge2$, and $g'$ divides both $b-a'$ and $b-a-1$.
Therefore
\begin{equation}\label{eq:congruence}
              a'-a=(b-a)-(b-a')\equiv1\pmod{g'} .
\end{equation}
Color the residue classes modulo $g'$ with at most three colors so that the
classes of $i$ and $i+1$ receive different colors for every integer $i$. This
is possible because $g'\ge2$. Give each interval the color of the residue
class of its left end. By \eqref{eq:congruence}, chords whose intervals have
the same color do not cross.

It suffices to show that each of the three color classes contains at most
$D/g$ intervals. Fix a color class. Any two of its intervals are nested or
have disjoint interiors. For an interval $I=[a,b]$ in the class, let its
\emph{weight} be $\omega(I)=(b-a-1)/g$. This is a positive integer because $g$
divides the positive saving $b-a-1$. The \emph{children} of $I$ are the
maximal intervals among those in the class that are properly contained in $I$.
We claim that
\begin{equation}\label{eq:children}
             1\le \omega(I)-\sum_{J\text{ a child of }I}\omega(J) .
\end{equation}
Since the weights are integers, it suffices to show that the weights of the
children of $I$ sum to less than $\omega(I)$. This is clear if $I$ has no
child. If $I$ has exactly one child, then the child has smaller span, and
hence smaller weight, than $I$. If $I$ has $k\ge2$ children, then their
interiors are pairwise disjoint, so their spans sum to at most $b-a$ and their
weights sum to at most $(b-a-k)/g<\omega(I)$.

Now we sum \eqref{eq:children} over all intervals $I$ in the class. The left
sides sum to the size of the class. The intervals of the class that properly
contain a given interval $J$ are pairwise nested, so $J$ is a child of exactly
one interval unless $J$ is maximal in the class. Hence the weights of the
nonmaximal intervals cancel on the right side, and only the weights of the
maximal intervals remain. The maximal intervals have pairwise disjoint
interiors, so the savings of the corresponding chords sum to at most $D$, and
their weights sum to at most $D/g$. Thus the class contains at most $D/g$
intervals. Since there are at most three classes, $|F|\le3D/g$, and therefore
$|V(F)|\le2|F|\le6D/g\le14D/g$.
\end{proof}

\subsection{Proof of Theorem~\ref*{thm:vertices}}

The vertices $u$ and $v$ divide a Hamilton cycle into two $uv$-paths. If many
vertices of the longer path are incident with its chords, then we use
Theorem~\ref{thm:path}, which we prove in the next subsection. Otherwise, many
edges join the two paths, and we use Lemma~\ref{lem:two}.

\begin{proof}[Proof of Theorem~\ref{thm:vertices} assuming Theorem~\ref{thm:path}
and Lemma~\ref{lem:two}]
Let $C$ be a Hamilton cycle of $G$, and let $P$ and $Q$ be the two
$uv$-paths in $C$, where $e(P)\ge e(Q)$. Since $e(P)+e(Q)=n\ge4$, the path
$P$ has $e(P)-1\ge n/2-1\ge n/4$ internal vertices. In particular, the edge
$uv$ does not belong to $P$. Since $\delta(G)\ge3$, each internal vertex of
$P$ is incident with an edge in $E(G)\setminus E(C)$, and this edge is
different from $uv$.

Let $F$ be the set of edges in $E(G)\setminus E(C)$ that have both ends on $P$
and are incident with an internal vertex of $P$. Then $F$ is a set of chords
of $P$, and $uv\notin F$. Suppose first that at least $n/8$ internal vertices
of $P$ belong to $V(F)$. By Theorem~\ref{thm:path},
\[
 |\LL_{G-uv}(u,v)|\ge|\LL_{P+F}(u,v)|
      \ge 1+10^{-12}\cdot\frac n8\ge 1+10^{-13}n .
\]

Suppose now that fewer than $n/8$ internal vertices of $P$ belong to $V(F)$.
Then at least $n/4-n/8=n/8$ internal vertices of $P$ have a neighbor among the
internal vertices of $Q$. For each of these vertices of $P$, choose one edge
that joins it to an internal vertex of $Q$. The paths $P-v$ and $Q-u$ are
disjoint, and they have $u$ and $v$, respectively, as an end. We apply
Lemma~\ref{lem:two} to these two paths and the chosen edges with $x=u$ and
$y=v$. Since $uv$ is not a chosen edge, we obtain
\[
 |\LL_{G-uv}(u,v)|\ge 10^{-10}\cdot\frac n8 .
\]

To obtain the additive constant in the theorem, we also show that
$|\LL_{G-uv}(u,v)|\ge2$. Since $Q$ has an
internal vertex, neither $P$ nor $Q$ contains the edge $uv$. Hence
$e(P)$ and $e(Q)$ belong to $\LL_{G-uv}(u,v)$. Fix a chosen edge $wz$ with
$w$ on $P$ and $z$ on $Q$. One $uv$-path follows $P$ from $u$ to $w$, uses
$wz$, and follows $Q$ from $z$ to $v$. Another $uv$-path follows $Q$ from
$u$ to $z$, uses $wz$, and follows $P$ from $w$ to $v$. Together, these two
paths use each edge of $C$ once and the edge $wz$ twice, so the sum of
their lengths is $n+2$. Since $e(P)+e(Q)=n$, the four lengths are not all
equal. Therefore
\[
 |\LL_{G-uv}(u,v)|\ge\max\{2,\,10^{-10}n/8\}\ge1+10^{-13}n .
\]
The last inequality is clear if $10^{-13}n\le1$. Otherwise, it follows from
$1+10^{-13}n<2\cdot10^{-13}n$.
\end{proof}

\subsection{Proof of Theorem~\ref*{thm:path}}

It remains to deduce Theorem~\ref{thm:path} from Lemmas~\ref{lem:two}
and~\ref{lem:divisor}. We use induction on $|V(F)|$ and delete an edge of $P$
to obtain two halves, each containing about half of the vertices of $V(F)$.
The proof has two cases. In Case~1, many vertices of $V(F)$ are incident only
with chords that join the two halves, and we use Lemma~\ref{lem:two}. In
Case~2, we join a path in one half to a path in the other half. The numbers of
edges that these two paths save in comparison with the two halves add up, so
we use the induction hypothesis for both halves, Kneser's theorem on sums of
sets, and Lemma~\ref{lem:divisor}.

\begin{proof}[Proof of Theorem~\ref{thm:path} assuming Lemma~\ref{lem:two}]
Let $\gamma=10^{-12}$. We show that $|\LL_{P+F}(u,v)|\ge1+\gamma|V(F)|$ by
induction on $|V(F)|$. This is clear if $F=\emptyset$. If $F\ne\emptyset$,
then $|\LL_{P+F}(u,v)|\ge2$, because a path that uses a single chord is
shorter than $P$. This proves the assertion if $|V(F)|<20$. Thus suppose
$|V(F)|\ge20$.

Delete an edge of $P$ so that each of the two resulting paths contains at
least $\lfloor|V(F)|/2\rfloor$ vertices of $V(F)$. Let $X$ and $Y$ be the
resulting paths that contain $u$ and $v$, respectively. Let $F_X$ and $F_Y$ be
the sets of chords in $F$ with both ends on $X$ and with both ends on $Y$,
respectively. Let $U=V(F)\setminus\bigl(V(F_X)\cup V(F_Y)\bigr)$. Every chord
in $F$ that is incident with a vertex of $U$ joins $X$ to $Y$. Moreover,
\begin{equation}\label{eq:lost}
                 |V(F)|=|V(F_X)|+|V(F_Y)|+|U| .
\end{equation}
We distinguish two cases according to the size of $U$.

\medskip
\noindent\emph{Case 1: $|U|\ge|V(F)|/10$.} One of $X$ and $Y$ contains at
least $|V(F)|/20$ vertices of $U$. For each of these vertices, choose a chord
in $F$ that is incident with it. We apply Lemma~\ref{lem:two} to the chosen
chords and to the prescribed ends $u$ and $v$, where the path that contains
these vertices of $U$ plays the role of $X$ in the lemma. We obtain
\[
 |\LL_{P+F}(u,v)|\ge10^{-10}\cdot\frac{|V(F)|}{20}=5\gamma|V(F)| .
\]
Since also $|\LL_{P+F}(u,v)|\ge2$, we conclude that
$|\LL_{P+F}(u,v)|\ge\max\{2,\,5\gamma|V(F)|\}\ge1+\gamma|V(F)|$.

\medskip
\noindent\emph{Case 2: $|U|<|V(F)|/10$.} In this case, we add the savings on
$X$ and on $Y$. Since $|V(F)|\ge20$, each of $|V(F_X)|$ and $|V(F_Y)|$ is at
least
\begin{equation}\label{eq:halves}
             \lfloor|V(F)|/2\rfloor-|U|\ge|V(F)|/3 .
\end{equation}
Let $A=\SSav(X,F_X)$ and $B=\SSav(Y,F_Y)$. By symmetry, we may assume that
$\max A\ge\max B$. Let $d=\max A$. Then $d\ge\max B>0$ because
$F_Y\ne\emptyset$. Let $a\in A$ and $b\in B$. We take a path in $X+F_X$
between the ends of $X$ that saves $a$ edges and a path in $Y+F_Y$ between the
ends of $Y$ that saves $b$ edges, and we join them by the deleted edge of $P$.
The result is a $uv$-path in $P+F$ that saves $a+b$ edges. Hence
$A+B\subseteq\SSav(P,F)$, and
\[
                 |\LL_{P+F}(u,v)|=|\SSav(P,F)|\ge|A+B| .
\]
It therefore suffices to show that $|A+B|-1\ge\gamma|V(F)|$. Both $V(F_X)$ and
$V(F_Y)$ are proper subsets of $V(F)$, so by the induction hypothesis,
\begin{equation}\label{eq:indsav}
 |A|-1\ge\gamma|V(F_X)|\qquad\text{and}\qquad |B|-1\ge\gamma|V(F_Y)| .
\end{equation}

By \eqref{eq:indsav} and \eqref{eq:lost}, the inequality $|A+B|\ge|A|+|B|-1$
gives only $|A+B|-1\ge\gamma(|V(F)|-|U|)$. To compensate for the vertices in
$U$, we use Kneser's addition theorem~\cite{DeVos}. This theorem states that
if $S$ and $T$ are nonempty finite subsets of an abelian group and
$K=\{z:S+T+z=S+T\}$ is the stabilizer of $S+T$, then
\begin{equation}\label{eq:kneserthm}
                 |S+T|\ge|S+K|+|T+K|-|K| .
\end{equation}

Since $0$ and $d$ belong to $A$, each $b\in B$ yields two elements $b$ and
$d+b$ of $A+B$ in the same residue class modulo $d$. We therefore compare
$A+B$ with its image modulo $d$ and apply Kneser's theorem to this image. A
bar denotes reduction modulo $d$, and from now on $K$ denotes the stabilizer
of $\bar A+\bar B$ in $\Z/d\Z$. We claim that
\begin{equation}\label{eq:kneser}
 |A+B|\ge |B|+|\bar A+\bar B|
      \ge |B|+|\bar A+K|+|\bar B+K|-|K|.
\end{equation}
To prove the first inequality, note that for each $b\in B$, the
element $d+b$ is not the least element of $A+B$ in its residue class, because
$b$ is a smaller one. Hence $A+B$ contains the $|B|$ elements $d+b$ with
$b\in B$ and, in addition, the least element of each of the $|\bar A+\bar B|$
residue classes that it meets. The second inequality is \eqref{eq:kneserthm}
with $S=\bar A$ and $T=\bar B$.

To use \eqref{eq:kneser}, we compare $\bar A$ and $\bar B$ with $A$ and $B$.
All elements of $A$ and $B$ lie between $0$ and $d$. Among the integers from
$0$ to $d$, only $0$ and $d$ are congruent modulo $d$. Hence
$|\bar A|=|A|-1$ and $|\bar B|\ge|B|-1$.

In \eqref{eq:kneser} we gain from the difference $|\bar B+K|-|K|$, which is
positive only if $\bar B\not\subseteq K$. If $\bar B\subseteq K$, then we use
instead that the elements of $B$ have a common divisor. We therefore
distinguish these two cases.

\medskip
\noindent\emph{Case 2a: $\bar B\not\subseteq K$.} The set $\bar B+K$ contains
at least two cosets of $K$, because $0\in\bar B$. Thus
\[
 |\bar B+K|-|K|\ge\tfrac12|\bar B+K|\ge\tfrac12|\bar B|
                    \ge\tfrac12(|B|-1) .
\]
We substitute this bound and $|\bar A+K|\ge|A|-1$ into \eqref{eq:kneser} and
then use \eqref{eq:indsav} and \eqref{eq:lost}. This gives
\[
 |A+B|-1\ge (|A|-1)+\tfrac32(|B|-1)
          \ge\gamma\bigl(|V(F)|-|U|+\tfrac12|V(F_Y)|\bigr)
          \ge\gamma |V(F)| ,
\]
where the last inequality holds because $\frac12|V(F_Y)|\ge|V(F)|/6$ by
\eqref{eq:halves} and $|U|<|V(F)|/10$.

\medskip
\noindent\emph{Case 2b: $\bar B\subseteq K$.} Let $g=d/|K|$. The subgroup $K$
of $\Z/d\Z$ consists of the residue classes of the multiples of $g$. Since
$\bar B\subseteq K$ and $g$ divides $d$, every element of $B$ is divisible by
$g$. Moreover, $K\subseteq\bar A+\bar B$ because $0\in\bar A+\bar B$. By the
first inequality in \eqref{eq:kneser}, by Lemma~\ref{lem:divisor} applied to
the path $Y$, the set $F_Y$, and the divisor $g$, and by \eqref{eq:halves},
\[
 |A+B|-1\ge |K|=\frac d g\ge\frac{\max B}{g}
                 \ge\frac{|V(F_Y)|}{14}\ge\frac{|V(F)|}{42}
                 \ge\gamma |V(F)| .
\]
This completes the induction step.
\end{proof}

\section[Proof of Lemma~\ref*{lem:two}]{Proof of Lemma~\ref{lem:two}}\label{sec:two}

We prove Lemma~\ref{lem:two} by induction on $m$. Supposing that the lemma
fails for $F$, we construct $xy$-paths whose lengths contain a translate of a
sumset $A+B$. As in the proof of Buci\'c, Gishboliner, and Sudakov~\cite{BGS},
these paths pass through several sets of edges in $F$ one after another, so
the sets must occur in the same order on $X$ and on $Y$. The proof has three
steps. In Step~1, we find four large sets in such an order. In Step~2, we
select small sets, called blocks, within two of them. The edges in the other
two sets can be used to pass between $X$ and $Y$. In Step~3, we define $A$ and
$B$. In Steps~2 and~3, we distinguish whether $y$ is the last or the first
vertex of $Y$ in this order.

The induction hypothesis gives a lower bound on $|A|$ that is too small by a
constant factor, because $A$ comes from only one of the four large sets. We
compensate for this loss by bounding $|B-B|$ or $|B+B|$ from below without
induction, and the Pl\"unnecke--Ruzsa inequality then yields a contradiction.

\subsubsection*{Setup}

Let $X$, $Y$, $x$, $y$, $F$, $m$, and $H=(X\cup Y)+F$ be as in
Lemma~\ref{lem:two}. Let $\rho=10^{-10}$ be the coefficient in this lemma, and
let $\eta=10^{-3}$. The large sets in Step~1 will have at least $\eta m$ edges
each. We write $X=x_0x_1\cdots x_r$ with $x=x_0$. The induction hypothesis is
that Lemma~\ref{lem:two} holds for all pairs of disjoint paths with prescribed
ends and all sets of fewer than $m$ edges between them.

Suppose first that some
vertex $z$ of $Y$ is incident with at least $\eta m$ edges in $F$. For each
such edge $x_iz$, consider the $xy$-path that follows $X$ from $x_0$ to $x_i$,
uses $x_iz$, and follows $Y$ from $z$ to $y$. These paths have distinct
lengths because their vertices $x_i$ are distinct. Hence $|\LL_H(x,y)|\ge\eta
m\ge\rho m$. In particular, this settles the case $m=1$.

We may therefore assume that each vertex of $Y$ is incident with fewer than
$\eta m$ edges in $F$. Suppose to the contrary that
\begin{equation}\label{eq:few}
                      |\LL_H(x,y)|<\rho m .
\end{equation}

\subsubsection*{Step 1: four large sets}

In this step, we find four large sets of edges that occur in the same order on
$X$ and on $Y$. We first make this notion precise. Let $Y=y_0y_1\cdots y_s$,
where we choose the direction of $Y$ in Lemma~\ref{lem:four} below. For a
nonempty set $S$ of edges between $X$ and $Y$, let $X_S$ and $Y_S$ be the
minimal subpaths of $X$ and $Y$ that contain the ends of all edges in $S$, and
let $H_S=(X_S\cup Y_S)+S$. For a subpath $R$ of $X$ or $Y$, let $\first{R}$
and $\last{R}$ be its first and last vertices in the given order.

Nonempty sets $S_1,\ldots,S_t$ of edges between $X$ and $Y$ are called
\emph{parallel} if, for $1\le h<t$, every vertex of $X_{S_h}$ precedes every
vertex of $X_{S_{h+1}}$ on $X$ and every vertex of $Y_{S_h}$ precedes every
vertex of $Y_{S_{h+1}}$ on $Y$. In this case, we also say that $S_h$ precedes
$S_{h'}$ for $h<h'$. The graphs $H_{S_1},\ldots,H_{S_t}$ are then pairwise
disjoint.

The following lemma yields the four large sets.

\begin{lemma}\label{lem:four}
Let $X$, $Y$, $F$, and $m$ be as in Lemma~\ref{lem:two}, and let
$\eta=10^{-3}$. If each vertex of $Y$ is incident with fewer than $\eta m$
edges in $F$, then, after reversing the order of $Y$ if necessary, there are
parallel sets $F_1,F_2,F_3,F_4\subseteq F$, each of size at least $\eta m$.
\end{lemma}

\begin{proof}
We follow the partition argument of Buci\'c, Gishboliner, and
Sudakov~\cite[Lemma 4.1]{BGS} with explicit constants. We divide each path
into at most $21$ parts and find four pairs of parts, each joined by many
edges, that occur in the same order on $X$ and on $Y$. Some vertex of $Y$ is
incident with an edge in $F$, so $1<\eta m$. Since each vertex of $X$ is
incident with at most one edge in $F$, every vertex of $X\cup Y$ is incident
with fewer than $\eta m$ edges in $F$.

We partition each of $X$ and $Y$ into consecutive subpaths, called
\emph{parts}. We repeatedly take as the next part the shortest initial
segment of the remaining path that is incident with at least $m/20$ edges in
$F$. If no such segment exists, then the remaining vertices, if any, form the
last part. Each path has at most $21$ parts, because all parts except
possibly the last one are incident with at least $m/20$ edges in $F$. By the
minimal choice of the segments, each part is incident with at most
$m/20+\eta m=0.051m$ edges in $F$.

Let $\Gamma$ be the bipartite graph whose vertices are the parts of $X$ and
the parts of $Y$, where a part of $X$ and a part of $Y$ are adjacent if at
least $\eta m$ edges in $F$ join them. There are at most $21^2$ pairs of
parts, and fewer than $\eta m$ edges in $F$ join each nonadjacent pair. Hence
at least $(1-21^2\eta)m=0.559m$ edges in $F$ join adjacent pairs. Any nine
parts are incident with at most $9(0.051m)=0.459m<0.559m$ edges in $F$, so
$\Gamma$ has no vertex cover of size at most nine. By K\H{o}nig's theorem,
$\Gamma$ has a matching of size ten. List the ten pairs of this matching in
the order of their parts on $X$. By the Erd\H{o}s--Szekeres theorem~\cite{ES},
the parts on $Y$ of some four of these pairs occur in the same order or in the
reverse order. In the second case, we reverse the order of $Y$. For each of
the four pairs, the edges in $F$ that join its two parts form one of the
desired sets.
\end{proof}

By Lemma~\ref{lem:four}, we can fix the order $Y=y_0y_1\cdots y_s$ so that
there are parallel sets $F_1,F_2,F_3,F_4\subseteq F$, each of size at least
$\eta m$. The prescribed end $y$ is now $y_s$ or $y_0$.

\subsubsection*{Step 2: small blocks}

Within $F_1$ and within $F_3$, we now select small parallel sets $\{f_h\}\cup
T_h$, which we call \emph{blocks}. These blocks are sets of edges and should
not be confused with the blocks of a graph. By a path in a block $S$ we mean a
path in $H_S$. In each block, the edge $f_h$ has a special position: on one of
the two paths, the end of $f_h$ comes first among the ends of all edges in the
block, and on the other path it comes last. We will combine $f_h$ with each of
the edges in $T_h$ to obtain paths of many different lengths.

The next lemma provides such blocks. We will apply it with $E=F_1$ and with
$E=F_3$. By the inequality \eqref{eq:mass} below, the number $t$ of blocks or
the total size of the sets $T_h$ is at least a constant times $|E|$. This
suffices, because many blocks also yield many path lengths. In the similar
result~\cite[Lemma 4.2]{BGS}, a factor of order $\log|E|$ is lost. To prove
\eqref{eq:mass}, we compare the positions of each edge in the orders on $X$
and on $Y$, and we choose an edge for which these positions differ most.

\begin{lemma}\label{lem:ranks}
Fix the orders of the disjoint paths $X$ and $Y$, and let $E$ be a finite set
of edges between $X$ and $Y$, no two of which have the same end on $X$. Then
there are parallel sets $S_h=\{f_h\}\cup T_h\subseteq E$ for $1\le h\le t$,
where $f_h\notin T_h$ and $T_h$ may be empty, such that
\begin{equation}\label{eq:mass}
                         |E|\le t+4\sum_{h=1}^t |T_h|
\end{equation}
and one of the following holds for each $h$.
\begin{enumerate}
\item[\textup{(i)}] The edge $f_h$ joins $\first{X_{S_h}}$ to
$\last{Y_{S_h}}$. Every edge in $T_h$ has its end on $X$ strictly after that
of $f_h$, and its end on $Y$ is before that of $f_h$ or equal to it.
\item[\textup{(ii)}] The edge $f_h$ joins $\last{X_{S_h}}$ to
$\first{Y_{S_h}}$. Every edge in $T_h$ has its end on $X$ strictly before that
of $f_h$, and its end on $Y$ is after that of $f_h$ or equal to it.
\end{enumerate}
\end{lemma}

\begin{proof}
Since distinct edges in $E$ have distinct ends on $X$, the second sentence of
\textup{(i)} follows from the first one, and the same holds for \textup{(ii)}.
It remains to find parallel sets that satisfy \eqref{eq:mass} in which each
edge $f_h$ has one of the two positions. We use induction on $|E|$,
independently of the induction for Lemma~\ref{lem:two}. If $E=\emptyset$, then
we take $t=0$. Let $E\ne\emptyset$. List the edges in $E$ in the order of
their ends on $X$, and let $p(e)$ be the position of $e$ in this list. Also
list the edges in $E$ in the order of their ends on $Y$, where edges with the
same end on $Y$ are listed in decreasing order of $p$. Let $q(e)$ be the
position of $e$ in this second list. We say that $e$ \emph{strictly precedes}
$e'$ if the end of $e$ strictly precedes the end of $e'$ on both $X$ and $Y$.
By the choice of the second list,
\begin{equation}\label{eq:precede}
 \text{if } p(e)<p(e') \text{ and } q(e)<q(e'), \text{ then } e
 \text{ strictly precedes } e' .
\end{equation}

Let $d=\max_{e\in E}|p(e)-q(e)|$. If $d=0$, then the sets $\{e\}$ with $e\in
E$ are parallel by \eqref{eq:precede}. These sets satisfy the lemma with
$t=|E|$ and $T_h=\emptyset$ for all $h$.

Suppose that $d\ge1$, and choose an edge $f\in E$ with $|p(f)-q(f)|=d$. If we
reverse the orders of both $X$ and $Y$, then both lists are reversed, the
order of any sequence of parallel sets is reversed, and the two
possibilities for $f_h$ in the lemma are interchanged. Therefore, we may
assume that $q(f)=p(f)+d$. Let $k=p(f)$. There are $k+d-1$ edges $e$ with
$q(e)<k+d$, and at most $k-1$ of them satisfy $p(e)<k$. Hence at least $d$
edges $e$ satisfy both $p(e)>k$ and $q(e)<k+d$. Let $T$ be a set of $d$ such
edges, and let $S=\{f\}\cup T$. In the order on $X$, the end of $f$ precedes
the end of every edge in $T$. In the order on $Y$, the end of $f$ is not
before the end of any edge in $T$. Thus $f$ joins $\first{X_S}$ to
$\last{Y_S}$.

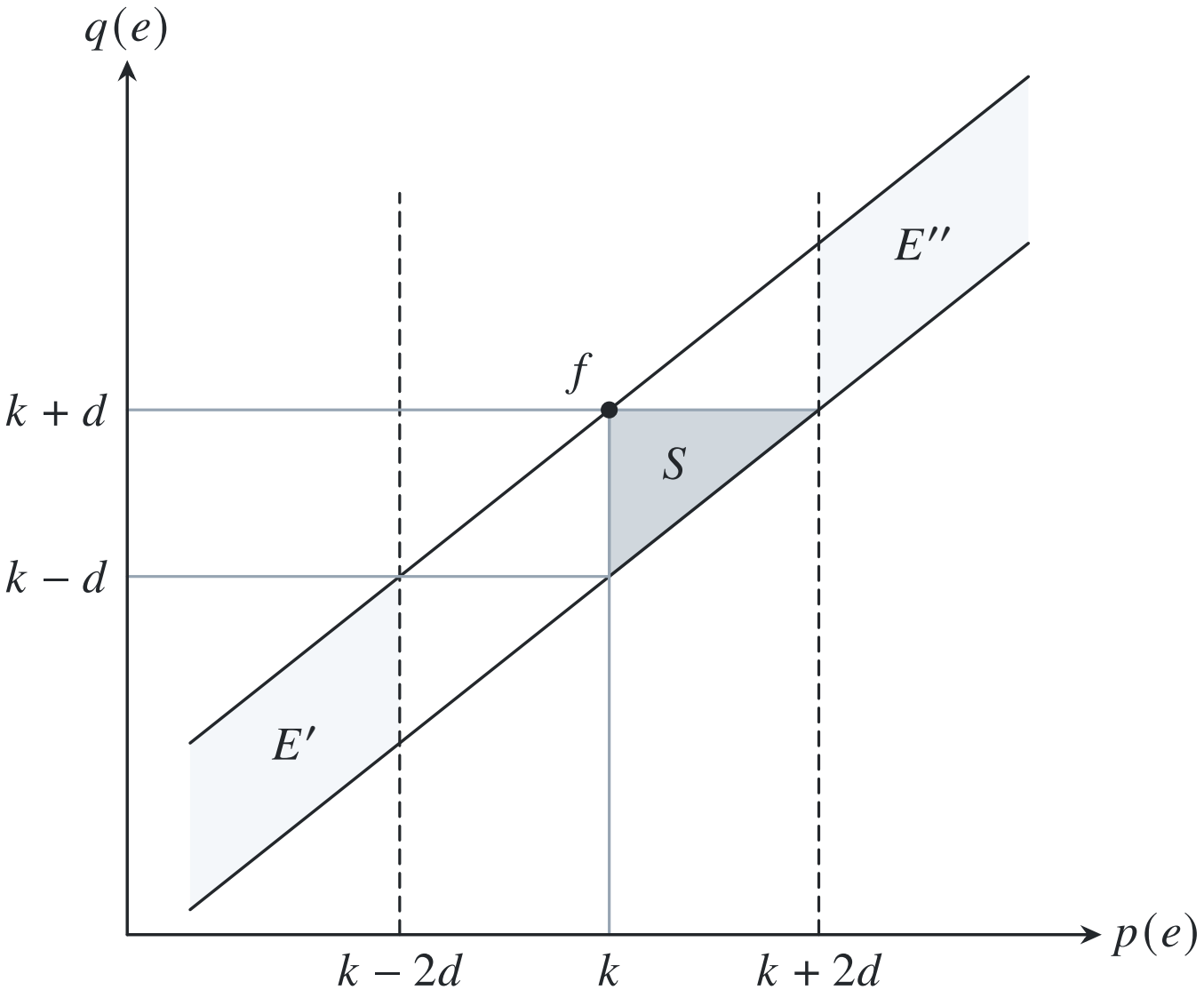
\begin{figure}[!htbp]
\centering
\begin{tikzpicture}[of diagram,x=.78cm,y=.62cm]
  \fill[ofRegionFill] (-4,-5)--(-2,-3)--(-2,-1)--(-4,-3)--cycle;
  \fill[ofRegionFill] (2,1)--(4,3)--(4,5)--(2,3)--cycle;
  \draw[of thin,fill=ofRegionBorder!45] (0,1)--(0,-1)--(2,1)--cycle;
  \draw[of edge,line width=.65pt] (-4,-3)--(4,5);
  \draw[of edge,line width=.65pt] (-4,-5)--(4,3);
  \draw[of edge,line width=.6pt,dash pattern=on 3pt off 2pt] (-2,-5.3)--(-2,3.6);
  \draw[of edge,line width=.6pt,dash pattern=on 3pt off 2pt] (2,-5.3)--(2,3.6);
  \draw[of thin] (0,-5.3)--(0,1); \draw[of thin] (-4.6,1)--(0,1); \draw[of thin] (-4.6,-1)--(0,-1);
  \draw[of arrow] (-4.6,-5.3)--(4.7,-5.3) node[right] {$p(e)$};
  \draw[of arrow] (-4.6,-5.3)--(-4.6,5.2) node[above] {$q(e)$};
  \foreach \x/\t in {-2/{k-2d},0/k,2/{k+2d}} \node[below=2pt] at (\x,-5.3) {$\t$};
  \foreach \y/\t in {-1/{k-d},1/{k+d}} \node[left=2pt] at (-4.6,\y) {$\t$};
  \node[of vertex,label={above left:$f$}] at (0,1) {};
  \node at (.62,.36) {$S$}; \node at (-3,-3) {$E'$}; \node at (3,3) {$E''$};
\end{tikzpicture}
\caption{The sets $S$, $E'$, and $E''$ in the proof of
Lemma~\ref{lem:ranks}. An edge $e$ is represented by the point $(p(e),q(e))$.
By the choice of $d$, all these points lie on or between the two slanted lines
$q(e)=p(e)+d$ and $q(e)=p(e)-d$. The
points for $S$ lie in the dark triangle, and the points for $E'$ and $E''$ lie
in the light regions. At most $4d$ edges satisfy $k-2d<p(e)\le k+2d$, which is
the range between the two dashed lines.}
\label{fig:positions}
\end{figure}

We will apply the induction hypothesis to a set $E'$ of edges that strictly
precede every edge in $S$ and to a set $E''$ of edges that every edge in $S$
strictly precedes; see Figure~\ref{fig:positions}. Every edge $e\in S$
satisfies $p(e)\ge k$ and $q(e)\le k+d$. By the choice of $d$, it also
satisfies $p(e)\le q(e)+d\le k+2d$. Moreover, $q(e)>k-d$. This is clear if
$e=f$, and it follows from $q(e)\ge p(e)-d>k-d$ if $e\in T$. Let $E'$ be the
set of edges $e$ with $p(e)\le k-2d$, and let $E''$ be the set of edges $e$
with $p(e)>k+2d$. No edge in $S$ belongs to $E'\cup E''$. The edges in
$E\setminus(E'\cup E'')$ satisfy $k-2d<p(e)\le k+2d$, so there are at most
$4d=4|T|$ of them. Every edge $e\in E'$ satisfies $p(e)<k$ and $q(e)\le
p(e)+d\le k-d$, so $e$ strictly precedes every edge in $S$ by
\eqref{eq:precede}. Similarly, every edge $e\in E''$ satisfies $p(e)>k+2d$ and
$q(e)\ge p(e)-d>k+d$, so every edge in $S$ strictly precedes $e$. Since $E'$
and $E''$ have fewer than $|E|$ edges each, the induction hypothesis yields a
sequence of parallel sets for each of them, and we insert $S$ between the two
sequences. If these sequences have $t'$ and $t''$ members, respectively, then
the resulting $t=t'+t''+1$ sets are parallel. The inequality \eqref{eq:mass}
follows by adding the inequalities for $E'$ and $E''$ to $|E\setminus(E'\cup
E'')|\le4|T|$.
\end{proof}

We now apply Lemma~\ref{lem:ranks} to $F_1$ and to $F_3$. The condition that
we impose on $T_h$ depends on $y$. If $y=y_s$, then we use one path in each
block, and a single edge in $T_h$ already gives a choice between two lengths.
If $y=y_0$, then a path from $x_0$ to $y_0$ that reaches the later blocks
passes through the earlier blocks twice. We therefore need two disjoint paths
through a block. We say that two edges $x_iy_j$ and $x_ky_\ell$ with $i<k$
\emph{interlace} if $j>\ell$. Two disjoint paths that run along $X$ and along
$Y$ can exchange their last vertices by using two interlacing edges in a
block. One path then goes from $X$ to $Y$, and the other goes from $Y$ to $X$.
Therefore, if $y=y_0$, we require that every edge in $T_h$ interlaces $f_h$.
We define the exchange in Step~3; see Figure~\ref{fig:exchange}. It leaves the
total length of the two paths unchanged only if the ends of the two edges are
consecutive on both paths. This happens for at most one edge in $T_h$, because
the edges in $T_h$ have distinct ends on $X$, and these ends all lie on the
same side of that of $f_h$. We therefore also require that $|T_h|\ge2$.

The next claim provides such blocks and bounds the total size of the sets
$T_h$ from below. For its proof, we need the lengths of paths that use a
single edge between $X$ and $Y$. For an edge $e=x_iy_j$, let
\[
                       \lambda(e)=i+j\qquad\text{and}\qquad \tau(e)=i-j .
\]
The path that starts at $x_0$ and uses $e$ as its only edge between $X$ and
$Y$ has length $1+\lambda(e)$ if it ends at $y_0$ and length $s+1+\tau(e)$ if
it ends at $y_s$.

To combine independent choices of paths, we use the inequality
\begin{equation}\label{eq:sum}
 |A_1+\cdots+A_t|\ge1+\sum_{h=1}^t(|A_h|-1),
\end{equation}
which holds for nonempty finite sets $A_1,\ldots,A_t$ of integers and follows
by iterating $|A+B|\ge|A|+|B|-1$.

\begin{claim}\label{cl:blocks}
Each of the sets $F_1$ and $F_3$ contains parallel sets $S_h=\{f_h\}\cup T_h$,
where $f_h\notin T_h$, such that
\begin{equation}\label{eq:large}
                 \sum_h |T_h|\ge\eta m/12
\end{equation}
and each edge $f_h$ joins $\first{X_{S_h}}$ to $\last{Y_{S_h}}$ or
$\last{X_{S_h}}$ to $\first{Y_{S_h}}$. If $y=y_s$, then $T_h\ne\emptyset$ for
all $h$. If $y=y_0$, then $|T_h|\ge2$ and every edge in $T_h$ interlaces $f_h$
for all $h$.
\end{claim}

\begin{proof}
We prove the claim for $F_1$. The same proof applies to $F_3$, because it uses
only that $|F_1|\ge\eta m$ and that $F_1$ precedes $F_4$. Let $\{f_h\}\cup
T_h'$ for $1\le h\le t$ be the blocks that we obtain by applying
Lemma~\ref{lem:ranks} to $F_1$. Since $|F_1|\ge\eta m$, the inequality
\eqref{eq:mass} for $F_1$ gives
\begin{equation}\label{eq:rawmass}
                 \sum_{h=1}^t|T_h'|\ge(\eta m-t)/4 .
\end{equation}
We obtain the required blocks by deleting edges from the sets $T_h'$ and by
discarding some of the blocks. The remaining blocks are parallel. By
Lemma~\ref{lem:ranks}, the end of $f_h$ comes first among the ends of all
edges in $\{f_h\}\cup T_h'$ on one path, and it comes last on the other path.
This remains true after we delete edges from $T_h'$, so $f_h$ has the required
position. It remains to bound $t$ from above and to count the edges that we
delete.

\medskip
\noindent\emph{The case $y=y_s$.} We show that $t<3\rho m$. The edges
$f_1,\ldots,f_t$ belong to different blocks, so their ends occur in
this order on both $X$ and $Y$. We group them in this order into $\lfloor
t/3\rfloor$ triples of consecutive edges and ignore the remaining edges. Let
$e=x_iy_j$ and $e'=x_ky_\ell$ be two edges in the same triple, where $i<k$ and
$j<\ell$. Instead of following $X$ from $x_i$ to $x_k$, a path can use $e$,
follow $Y$ from $y_j$ to $y_\ell$, and use $e'$. We call this a \emph{detour}.
It changes the length of the path by
\[
                       2+(\ell-j)-(k-i)=2+\tau(e)-\tau(e').
\]
Suppose that this number is zero for the first and second edges of the triple
and also for the second and third edges. Then $\tau$ increases by two in both
steps, so the number equals $2-4=-2$ for the first and third edges. Hence each
triple contains two edges whose detour changes the length. We fix one such
detour for each triple. Now consider the $x_0y_s$-path that follows $X$ from
$x_0$ to the end of a fixed edge in $F_4$, uses this edge, and follows $Y$ to
$y_s$. Since $F_1$ precedes $F_4$ and different triples use disjoint subpaths
of $X$ and of $Y$, we can take any subset of the $\lfloor t/3\rfloor$ fixed
detours along this path. Thus $\LL_H(x_0,y_s)$ contains a translate of a sum
of $\lfloor t/3\rfloor$ sets of size two. By \eqref{eq:sum} and
\eqref{eq:few}, we obtain $t/3<1+\lfloor t/3\rfloor<\rho m$, so $t<3\rho m$.
Now \eqref{eq:rawmass} gives
\[
             \sum_{h=1}^t|T_h'|\ge(\eta m-3\rho m)/4\ge\eta m/12 .
\]
We discard the blocks with $T_h'=\emptyset$ and let $T_h=T_h'$ for the others.

\medskip
\noindent\emph{The case $y=y_0$.} Each edge $e\in F$ yields an $x_0y_0$-path
of length $1+\lambda(e)$. By \eqref{eq:few}, the function $\lambda$ takes
fewer than $\rho m$ values on $F$. If two edges belong to different blocks,
then the edge in the later block has the larger value of $\lambda$. Hence
$t<\rho m$. For each $h$, let $T_h$ be the set of edges in $T_h'$ whose end on
$Y$ is different from that of $f_h$. By Lemma~\ref{lem:ranks}, every edge in
$T_h$ interlaces $f_h$. The edges that we have deleted from the sets $T_h'$
have pairwise distinct values of $\lambda$. Indeed, two deleted edges in the
same block have the same end on $Y$ and distinct ends on $X$, and we have
already compared edges in different blocks. Thus we have deleted fewer than
$\rho m$ edges. Finally, we discard the blocks with $|T_h|\le1$, which contain
at most $t$ edges of the sets $T_h$ in total. By \eqref{eq:rawmass}, the
remaining blocks satisfy
\[
             \sum_h |T_h|\ge(\eta m-t)/4-\rho m-t\ge\eta m/12 . \qedhere
\]
\end{proof}

From now on, $S_h=\{f_h\}\cup T_h$ denotes one of the blocks that
Claim~\ref{cl:blocks} gives for $F_1$ or for $F_3$.

\subsubsection*{Step 3: a sumset}

\begin{figure}[!htbp]
\centering
\begin{tikzpicture}[of diagram]
  \begin{scope}
    \foreach \x/\t in {1.6/F_1,4.6/F_2,7.6/F_3,10.6/F_4}{
      \draw[of region] (\x-.95,-.3) rectangle (\x+.95,1.9); \node at (\x,2.15) {$\t$};}
    \draw[of thin] (0,1.6)--(12.2,1.6); \draw[of thin] (0,0)--(12.2,0);
    \draw[of red,of forward] (0,1.6)--(1.2,1.6);
    \draw[of red] (1.2,1.6)--(2,0);
    \draw[of red,of forward] (2,0)--(4.3,0);
    \draw[of red] (4.3,0)--(4.9,1.6);
    \draw[of red,of forward] (4.9,1.6)--(6.9,1.6);
    \draw[of red] (6.9,1.6)--(8.3,0)--(7.2,0);
    \draw[of red,of gap] (7.2,0)--(7.9,1.6);
    \draw[of red,of forward] (7.9,1.6)--(10.3,1.6);
    \draw[of red] (10.3,1.6)--(10.9,0);
    \draw[of red,of forward=.7] (10.9,0)--(12.2,0);
    \foreach \p in {(0,1.6),(1.2,1.6),(2,0),(4.3,0),(4.9,1.6),(6.9,1.6),(8.3,0),(7.2,0),(7.9,1.6),(10.3,1.6),(10.9,0),(12.2,0)} \node[of vertex] at \p {};
    \node[left=2pt] at (0,1.6) {$x_0$}; \node[right=2pt] at (12.2,0) {$y_s$};
    \node[right=2pt] at (12.2,1.6) {$X$}; \node[left=2pt] at (0,0) {$Y$};
    \draw[of thin,decorate,decoration={brace,mirror,amplitude=4pt}] (.65,-.42)--(2.55,-.42);
    \draw[of thin,decorate,decoration={brace,mirror,amplitude=4pt}] (3.65,-.42)--(11.55,-.42);
    \node at (1.6,-.82) {$A$}; \node at (7.6,-.82) {$B$};
    \node[of panel] at (6.1,-1.35) {(a) Case 1: $y=y_s$};
  \end{scope}
  \begin{scope}[yshift=-4.5cm]
    \foreach \x/\t in {1.6/F_1,4.6/F_2,7.6/F_3,10.6/F_4}{
      \draw[of region] (\x-.95,-.3) rectangle (\x+.95,1.9); \node at (\x,2.15) {$\t$};}
    \draw[of thin] (0,1.6)--(12.2,1.6); \draw[of thin] (0,0)--(12.2,0);
    \draw[of red,of forward] (0,1.6)--(1.2,1.6);
    \draw[of blue] (1.2,0)--(2,1.6);
    \draw[of red,of gap] (1.2,1.6)--(2,0);
    \draw[of red,of forward] (2,0)--(7.2,0);
    \draw[of red] (7.2,0)--(8,1.6);
    \draw[of red,of forward] (8,1.6)--(10.5,1.6);
    \draw[of blue] (0,0)--(1.2,0); \draw[of blue] (2,1.6)--(7.2,1.6);
    \draw[of blue,of gap] (7.2,1.6)--(8,0); \draw[of blue] (8,0)--(10.7,0);
    \draw[of edge,line width=1.1pt] (10.5,1.6)--(10.7,0);
    \foreach \p in {(0,1.6),(0,0),(1.2,1.6),(2,0),(1.2,0),(2,1.6),(7.2,0),(8,1.6),(7.2,1.6),(8,0),(10.5,1.6),(10.7,0)} \node[of vertex] at \p {};
    \node[left=2pt] at (0,1.6) {$x_0$}; \node[left=2pt] at (0,0) {$y_0$};
    \node[right=2pt] at (12.2,1.6) {$X$}; \node[right=2pt] at (12.2,0) {$Y$};
    \node[right=1pt] at (10.62,.8) {$g$};
    \draw[of thin,decorate,decoration={brace,mirror,amplitude=4pt}] (.65,-.42)--(2.55,-.42);
    \draw[of thin,decorate,decoration={brace,mirror,amplitude=4pt}] (3.65,-.42)--(11.55,-.42);
    \node at (1.6,-.82) {$A$}; \node at (7.6,-.82) {$B$};
    \node[of panel] at (6.1,-1.35) {(b) Case 2: $y=y_0$};
  \end{scope}
\end{tikzpicture}
\caption{Examples of the paths in Step~3. The shaded
regions indicate the sets $F_1,\ldots,F_4$. The parts marked $A$ and $B$
determine the elements of these two sets. In (a), the solid red path goes from
$x_0$ to $y_s$. In (b), the solid red path starts at $x_0$, the dashed blue
path starts at $y_0$, and an edge $g$ in $F_4$ joins them. The two paths
exchange their last vertices in $F_1$ and in $F_3$. Unused parts of $X$ and
$Y$ are thin and gray.}
\label{fig:routes}
\end{figure}
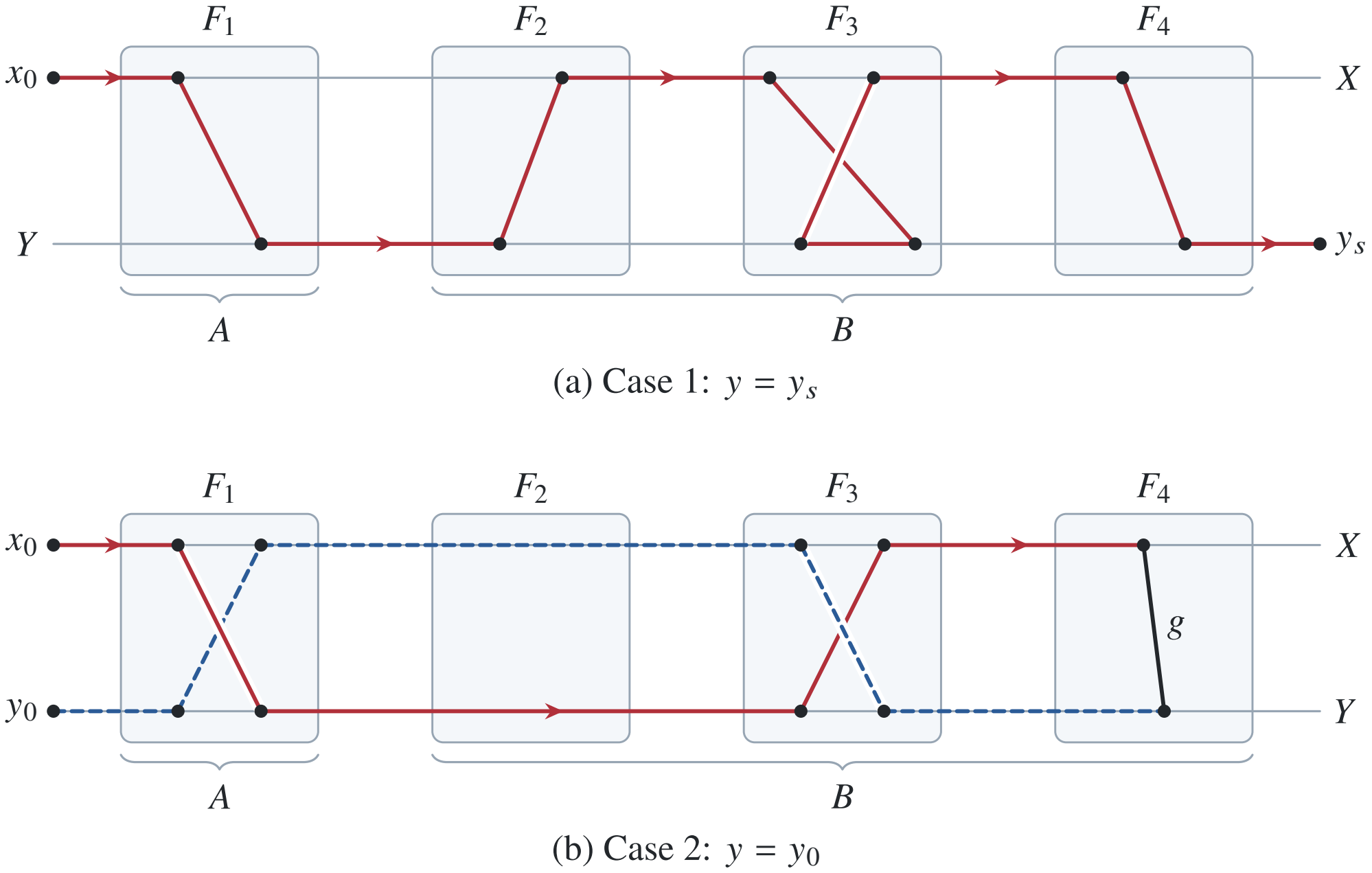

For $i\in\{1,2,3,4\}$, let $X_i=X_{F_i}$ and $Y_i=Y_{F_i}$. Let $H_1=H_{F_1}$
and $J=H_{F_2\cup F_3\cup F_4}$, where $H_S=(X_S\cup Y_S)+S$ as in Step~1. In
both cases below, we define $A$ by the lengths of paths in $H_1$ and $B$ by
the lengths of paths in $J$, and we show that $\LL_H(x,y)$ contains a
translate of $A+B$. To vary the lengths of the paths in $J$, we use the edges
in $F_3$. Edges in $F_4$ and, if $y=y_s$, also in $F_2$ serve as connections;
see Figure~\ref{fig:routes}.

To bound $|A+B|$ from below, we use that
\begin{equation}\label{eq:pr}
 |A+B|^2\ge |A|\max\{|B-B|,|B+B|\}
\end{equation}
for nonempty finite sets $A$ and $B$ of integers. This is a case of the
Pl\"unnecke--Ruzsa inequality~\cite{Petridis}, which implies that if
$|A+B|=\alpha|A|$, then $|B-B|\le\alpha^2|A|$ and $|B+B|\le\alpha^2|A|$. We
therefore need lower bounds on $|A|$ and on $|B-B|$ or $|B+B|$. Since an edge
$x_iy_j$ in $F$ is determined by $i$, we look for differences or sums of path
lengths that determine $i$.

\medskip
\noindent\textbf{Case 1: $y=y_s$.} In this case, we pass from $X$ to $Y$ inside $H_1$ and
then continue along $Y$ through $J$, where we vary the route inside the blocks
in $F_3$. Let
\[
             A=\LL_{H_1}(\first{X_1},\last{Y_1})\qquad\text{and}\qquad
             B=\LL_J(\first{Y_2},\last{Y_4}).
\]
Take a path in $H_1$ from $\first{X_1}$ to $\last{Y_1}$ and a path in $J$ from
$\first{Y_2}$ to $\last{Y_4}$. We join them by the subpath of $Y$ from
$\last{Y_1}$ to $\first{Y_2}$, and we add the subpath of $X$ from $x_0$ to
$\first{X_1}$ and the subpath of $Y$ from $\last{Y_4}$ to $y_s$. Since $H_1$
and $J$ are disjoint, this yields an $x_0y_s$-path in $H$. The three added
subpaths do not depend on the choice of the two paths. Hence $\LL_H(x_0,y_s)$
contains a translate of $A+B$. Since $|F_1|<m$, the induction hypothesis gives
$|A|\ge\rho|F_1|\ge\rho\eta m$. It remains to bound $|B-B|$ from below.

\begin{claim}\label{cl:diff}
If $y=y_s$, then $|B-B|\ge\eta m/48$.
\end{claim}

\begin{proof}
We construct two families of paths in each of many blocks $S_h$ in $F_3$. Let
$U_h$ and $W_h$ be the sets of lengths of the paths in the first and in the
second family, respectively. We show that $|U_h-W_h|$ is large and that $B$
contains translates of $\sum_hU_h$ and $\sum_hW_h$. It follows that $B-B$
contains a translate of $\sum_h(U_h-W_h)$, and \eqref{eq:sum} gives the
claimed bound.

A path that we choose in one block may end on $X$, while the path that we
choose in the next block starts on $Y$, or conversely. To connect such paths,
we leave out every second block. Among the blocks $S_h$ in $F_3$, we take
either all blocks with odd index or all blocks with even index, whichever have
the larger sum of $|T_h|$. We call them the \emph{selected} blocks and relabel
them in order. By \eqref{eq:large}, they satisfy $\sum_h |T_h|\ge\eta m/24$.
Between any two consecutive selected blocks lies a block that is not selected.
We fix one edge of this block.

\medskip
\noindent\emph{Two families of paths in one block.} Let $S_h$ be a selected
block, and let $X_{S_h}=u_0u_1\cdots u_p$ and $Y_{S_h}=v_0v_1\cdots v_q$.
Suppose first that $f_h=u_0v_q$. Every edge $e=u_iv_j$ in $T_h$ satisfies
$i>0$ and $j\le q$. For each such edge, consider the following two paths,
where arrows labeled $X$ and $Y$ indicate subpaths; see
Figure~\ref{fig:families}.
\[
 \begin{array}{lll}
 u_0\xrightarrow{f_h} v_q\xrightarrow{Y} v_j
     \xrightarrow{e} u_i\xrightarrow{X} u_p
     &\text{of length}& 2+q-j+p-i,\\[3pt]
 u_0\xrightarrow{X} u_i\xrightarrow{e} v_j\xrightarrow{Y} v_q
     &\text{of length}& i+1+q-j .
 \end{array}
\]
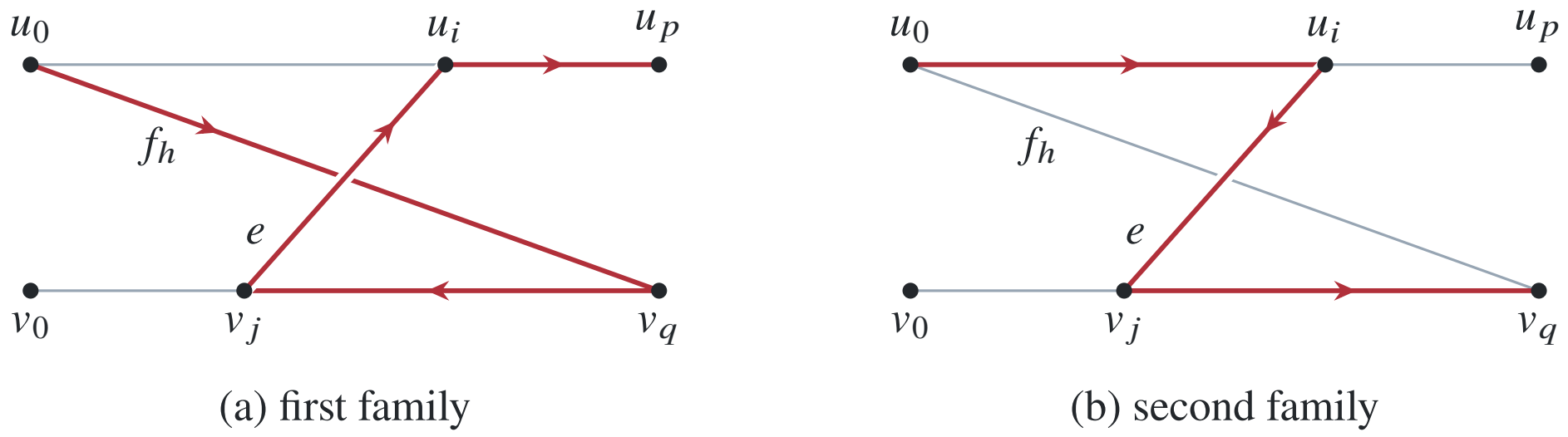
\begin{figure}[!htbp]
\centering
\begin{tikzpicture}[of diagram]
  \foreach \s in {0,7}{\begin{scope}[xshift=\s cm]
    \draw[of thin] (0,1.8)--(5,1.8); \draw[of thin] (0,0)--(5,0);
    \draw[of thin] (0,1.8)--(5,0); \draw[of thin] (3.3,1.8)--(1.7,0);
  \end{scope}}
  \draw[of red,of forward=.3] (0,1.8)--(5,0);
  \draw[of red,of forward] (5,0)--(1.7,0);
  \draw[of red,of gap,of forward=.75] (1.7,0)--(3.3,1.8);
  \draw[of red,of forward] (3.3,1.8)--(5,1.8);
  \begin{scope}[xshift=7cm]
    \draw[of red,of forward] (0,1.8)--(3.3,1.8);
    \draw[of red,of gap,of forward=.3] (3.3,1.8)--(1.7,0);
    \draw[of red,of forward] (1.7,0)--(5,0);
  \end{scope}
  \foreach \s in {0,7}{\begin{scope}[xshift=\s cm]
    \foreach \p in {(0,1.8),(3.3,1.8),(5,1.8),(0,0),(1.7,0),(5,0)} \node[of vertex] at \p {};
    \node[above=3pt] at (0,1.8) {$u_0$}; \node[above=3pt] at (3.3,1.8) {$u_i$}; \node[above=3pt] at (5,1.8) {$u_p$};
    \node[below=3pt] at (0,0) {$v_0$}; \node[below=3pt] at (1.7,0) {$v_j$}; \node[below=3pt] at (5,0) {$v_q$};
    \node[left] at (1.25,1.15) {$f_h$}; \node[left] at (1.95,.45) {$e$};
  \end{scope}}
  \node[of panel] at (2.5,-.95) {(a) first family};
  \node[of panel] at (9.5,-.95) {(b) second family};
\end{tikzpicture}
\caption{The two paths for an edge $e=u_iv_j$ in $T_h$ if
$f_h=u_0v_q$. The paths are solid red. Unused edges are thin and gray.}
\label{fig:families}
\end{figure}

The first family consists of the first paths for all $e\in T_h$. The second
family consists of the second paths for all $e\in T_h$ and the path formed by
$f_h$ alone. If $j=q$, then both subpaths of $Y$ consist of a single vertex,
and we still obtain two paths.

If $f_h=u_pv_0$, then we reverse the orders of
$X_{S_h}$ and $Y_{S_h}$, apply the same construction, and traverse the
resulting paths in the opposite direction. With respect to the original orders
of $X$ and $Y$, every path in the first family goes from $\first{X_{S_h}}$ to
$\last{X_{S_h}}$ in both cases. Every path in the second family goes from
$\first{X_{S_h}}$ to $\last{Y_{S_h}}$ if $f_h=u_0v_q$, and it goes from
$\first{Y_{S_h}}$ to $\last{X_{S_h}}$ if $f_h=u_pv_0$.

For an edge $e=u_iv_j$ in $T_h$, where the vertices are labeled after the
reversal if $f_h=u_pv_0$, the length of the first path minus the length of the
second path is
\[
             (2+q-j+p-i)-(i+1+q-j)=p+1-2i .
\]
Thus the numbers of edges on $Y$ cancel, and the difference determines $i$.
Since the edges in $T_h$ have distinct ends on $X$, we have
$|U_h-W_h|\ge|T_h|$. Moreover, $f_h$ is the only path of length one in the
second family, so $|W_h|\ge2$ and hence $|U_h-W_h|\ge2$. Therefore
\begin{equation}\label{eq:localdiff}
                |U_h-W_h|-1\ge\max\{|T_h|,2\}-1\ge |T_h|/2 .
\end{equation}

\medskip
\noindent\emph{Connecting the blocks.} Choose one path from the first family
of every selected block, or one path from the second family of every selected
block. We construct a path in $J$ from $\first{Y_2}$ to $\last{Y_4}$ that
contains all chosen paths in the order of the blocks. We start at
$\first{Y_2}$. If the chosen path in the first block starts on $Y$, then we
follow $Y$ to this block. If it starts on $X$, then we use a fixed edge in
$F_2$ to pass from $Y$ to $X$ and follow $X$ to this block. Between two
consecutive selected blocks, we follow $X$ or $Y$ if the two ends to be joined
lie on the same path. Otherwise, we use the fixed edge of the block between
them to pass from one path to the other. After the last block, we use a fixed
edge in $F_4$ to pass from $X$ to $Y$ if necessary, and we follow $Y$ to
$\last{Y_4}$. Since the blocks are parallel, this construction yields a path.
All paths in one family of a block have the same two ends, so the edges
outside the selected blocks do not depend on the choice of the paths within
the families. Hence $B$ contains a translate of $\sum_hU_h$, obtained from the
first families, and a translate of $\sum_hW_h$, obtained from the second
families. Consequently, $B-B$ contains a translate of $\sum_h(U_h-W_h)$. By
\eqref{eq:sum} and \eqref{eq:localdiff},
\[
           |B-B|\ge 1+\sum_h(|U_h-W_h|-1)
                    \ge\tfrac12\sum_h |T_h|\ge\eta m/48 . \qedhere
\]
\end{proof}

Thus $|A|\ge\rho\eta m$ and $|B-B|\ge\eta m/48$ in Case~1. We combine these
two bounds after Case~2, because the last step is the same in both cases.

\medskip
\noindent\textbf{Case 2: $y=y_0$.} Now the prescribed ends are the first vertices of $X$
and $Y$. We therefore start one path at $x_0$ and another path at $y_0$,
extend them disjointly through $H_1$, and join them in $J$. Let $A$ be the set
of all sums $e(R_1)+e(R_2)$, where $R_1$ and $R_2$ are disjoint paths in $H_1$
such that $R_1$ starts at $\first{X_1}$, $R_2$ starts at $\first{Y_1}$, and
their other ends are $\last{X_1}$ and $\last{Y_1}$ in either order. Let
\[
                         B=\LL_J(\first{X_2},\first{Y_2}).
\]
Given two such paths $R_1$ and $R_2$, we add the subpaths of $X$ and $Y$ from
$x_0$ to $\first{X_1}$, from $y_0$ to $\first{Y_1}$, from $\last{X_1}$ to
$\first{X_2}$, and from $\last{Y_1}$ to $\first{Y_2}$. This yields two
disjoint paths that start at $x_0$ and $y_0$ and end at $\first{X_2}$ and
$\first{Y_2}$ in either order. Together with any path in $J$ from
$\first{X_2}$ to $\first{Y_2}$, they form an $x_0y_0$-path in $H$. The added
subpaths do not depend on the choice of the paths. Hence $\LL_H(x_0,y_0)$
contains a translate of $A+B$.

The lower bounds on $|A|$ and on $|B-B|$ or $|B+B|$ both use the following
operation in a single block.

\begin{figure}[!htbp]
\centering
\begin{tikzpicture}[of diagram]
  \draw[of thin] (0,1.8)--(5,0); \draw[of thin] (3.3,1.8)--(1.7,0);
  \draw[of red,of forward] (0,1.8)--(5,1.8);
  \draw[of blue] (0,0)--(5,0);
  \begin{scope}[xshift=7.4cm]
    \draw[of thin] (0,1.8)--(5,1.8); \draw[of thin] (0,0)--(5,0);
    \draw[of blue] (0,0)--(1.7,0)--(3.3,1.8)--(5,1.8);
    \draw[of red,of gap,of forward=.3] (0,1.8)--(5,0);
  \end{scope}
  \foreach \s in {0,7.4}{\begin{scope}[xshift=\s cm]
    \foreach \p in {(0,1.8),(3.3,1.8),(5,1.8),(0,0),(1.7,0),(5,0)} \node[of vertex] at \p {};
    \node[above=3pt] at (0,1.8) {$x_i=X_{S_h}^-$};
    \node[above=3pt] at (3.3,1.8) {$x_k$}; \node[above=3pt] at (5,1.8) {$X_{S_h}^+$};
    \node[below=3pt] at (0,0) {$Y_{S_h}^-$}; \node[below=3pt] at (1.7,0) {$y_\ell$};
    \node[below=3pt] at (5,0) {$y_j=Y_{S_h}^+$};
    \node[left] at (1.25,1.15) {$f_h$}; \node[left] at (1.98,.45) {$e$};
  \end{scope}}
  \node[of panel] at (2.5,-1.2) {(a) before the exchange};
  \node[of panel] at (9.9,-1.2) {(b) after the exchange};
\end{tikzpicture}
\caption{The exchange at $e=x_ky_\ell$ if $f_h=x_iy_j$
joins $\first{X_{S_h}}$ to $\last{Y_{S_h}}$. The two disjoint paths are solid
red and dashed blue. After the exchange, the subpaths of $X$ between $x_i$ and
$x_k$ and of $Y$ between $y_\ell$ and $y_j$ are omitted.}
\label{fig:exchange}
\end{figure}
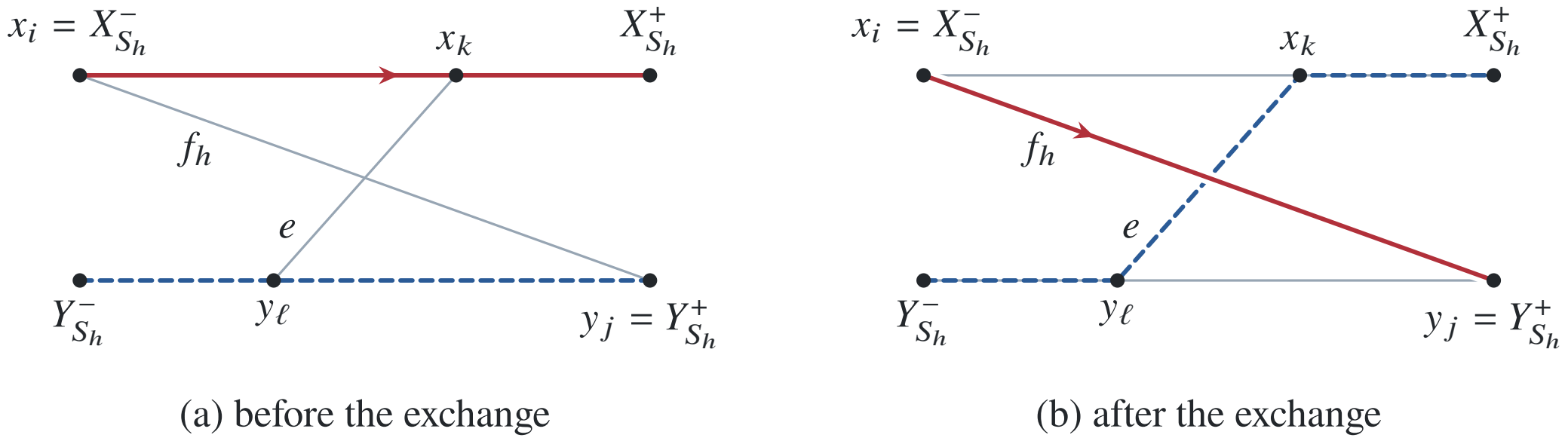

\medskip
\noindent\emph{Exchanging the last vertices of two paths.} Let $S_h$ be a
block in $F_1$ or in $F_3$. For each edge $e\in T_h$, we use $f_h$ and $e$ to
replace the disjoint paths $X_{S_h}$ and $Y_{S_h}$ by two other disjoint paths
that start at the same two vertices but have their last vertices exchanged.
Let $x_iy_j$ and $x_ky_\ell$ be the edges $f_h$ and $e$ in some order, where
$i<k$. Since these edges interlace, $j>\ell$. One path follows $X$ from
$\first{X_{S_h}}$ to $x_i$, uses the edge $x_iy_j$, and follows $Y$ to
$\last{Y_{S_h}}$. The other path follows $Y$ from $\first{Y_{S_h}}$ to
$y_\ell$, uses the edge $x_ky_\ell$, and follows $X$ to $\last{X_{S_h}}$. The
two paths are disjoint. In comparison with $X_{S_h}$ and $Y_{S_h}$, they omit
the $k-i$ edges of $X$ between $x_i$ and $x_k$ and the $j-\ell$ edges of $Y$
between $y_\ell$ and $y_j$, and they contain two new edges. Hence the total
length decreases by
\begin{equation}\label{eq:switch}
             d_h(e)=(k-i)+(j-\ell)-2=|\tau(e)-\tau(f_h)|-2\ge0 .
\end{equation}
We call this operation the \emph{exchange at $e$}; see
Figure~\ref{fig:exchange}. Two disjoint paths are changed in a similar way
in~\cite[Figure 10]{BGS} and~\cite[Section 2.3]{CFS}. Here we also use the
change of their total length.

Since $A$ now records pairs of paths, we cannot apply the induction hypothesis
to $F_1$ itself. We apply it in each block $S_h$ in $F_1$ instead.

\begin{claim}\label{cl:pairs}
If $y=y_0$, then $|A|\ge\rho\eta m/24$.
\end{claim}

\begin{proof}
We first bound the number of total lengths in each block and then combine the
blocks by \eqref{eq:sum}. For each block $S_h$ in $F_1$, let $A_h$ be the set
of total lengths of two disjoint paths in $H_{S_h}$ that start at
$\first{X_{S_h}}$ and $\first{Y_{S_h}}$ and end at $\last{X_{S_h}}$ and
$\last{Y_{S_h}}$, in either order. We show that
\begin{equation}\label{eq:blocklengths}
                    |A_h|\ge\max\{2,\,\rho|T_h|\} .
\end{equation}
If we reverse the orders of $X_{S_h}$ and $Y_{S_h}$, then the set $A_h$ does
not change. Hence we may assume that $f_h$ joins $\first{X_{S_h}}$ to
$\last{Y_{S_h}}$. We use $f_h$ alone as one of the two paths. The other path
must then join $\first{Y_{S_h}}$ to $\last{X_{S_h}}$ and avoid both ends of
$f_h$. Since every edge in $T_h$ interlaces $f_h$, the graph $H_{T_h}$
contains neither end of $f_h$, and we have $\first{Y_{S_h}}=\first{Y_{T_h}}$
and $\last{X_{S_h}}=\last{X_{T_h}}$. Thus every path in $H_{T_h}$ between
these two vertices can serve as the other path. Since $1\le|T_h|<m$, we can
apply the induction hypothesis to the paths $X_{T_h}$ and $Y_{T_h}$, the edge
set $T_h$, and the ends $\last{X_{T_h}}$ and $\first{Y_{T_h}}$. It follows
that such paths have at least $\rho|T_h|$ distinct lengths. Hence
$|A_h|\ge\rho|T_h|$.

To see that $|A_h|\ge2$, recall that $|T_h|\ge2$ and that
the edges in $T_h$ have distinct ends on $X$. All these ends come after the
end of $f_h$. Hence some edge $e\in T_h$ has its end on $X$ at distance at
least two from that of $f_h$. By \eqref{eq:switch}, $d_h(e)\ge2+1-2=1$, so the
exchange at $e$ yields two paths whose total length is smaller than that of
$X_{S_h}$ and $Y_{S_h}$. Both total lengths belong to $A_h$. This proves
\eqref{eq:blocklengths}, and it follows that
$|A_h|-1\ge|A_h|/2\ge\rho|T_h|/2$.

Now choose two such paths in each block $S_h$ in $F_1$. In every block, one
of the two paths ends on $X$ and the other ends on $Y$. Therefore, for every
choice of the paths, the subpaths of $X$ and $Y$ between consecutive blocks
connect the chosen pairs. By adding the subpaths of $X_1$ and $Y_1$ before
the first block and after the last block, we obtain two disjoint paths as in
the definition of $A$. Hence $A$ contains a translate of $\sum_hA_h$. By
\eqref{eq:sum} and \eqref{eq:large},
\[
             |A|\ge1+\sum_h(|A_h|-1)
                  \ge\tfrac{\rho}{2}\sum_h |T_h|
                  \ge\rho\eta m/24 . \qedhere
\]
\end{proof}

It remains to bound $|B-B|$ or $|B+B|$ from below.

\begin{claim}\label{cl:sum}
If $y=y_0$, then $|B-\sigma B|\ge\eta m/24$ for some $\sigma\in\{1,-1\}$, where
$B-\sigma B$ is $B-B$ if $\sigma=1$ and $B+B$ if $\sigma=-1$.
\end{claim}

\begin{proof}
For an edge $e=x_iy_j$ in $F$, we have $\lambda(e)+\tau(e)=2i$, and this
number determines $e$ because the edges in $F$ have distinct ends on $X$. For
many edges $e$ in $F_3$, we construct two elements of $B$. The first one is
$\lambda(e)+c$, where $c$ is the same for all $e$. The second one is
$-\tau(e)$ or $\tau(e)$ plus a number that depends only on the block of $e$,
where the sign is determined by the position of $f_h$ in this block. We choose
$\sigma$ so that the second element is $-\sigma\tau(e)$ plus such a number for
many edges, and we consider only these edges. If we subtract $\sigma$ times
the second element from the first one, then we obtain an element of $B-\sigma
B$ that equals $2i$ plus a number that depends only on the block. Hence these
elements are distinct for the edges in one block. We choose the second
elements so that the resulting elements of $B-\sigma B$ are also distinct for
edges in different blocks.

\medskip
\noindent\emph{Two kinds of elements of $B$.} For each edge $e\in F_3\cup
F_4$, consider the path in $J$ from $\first{X_2}$ to $\first{Y_2}$ that uses
only $e$ between $X$ and $Y$. Its length is $\lambda(e)+c$, where the integer
$c$ does not depend on $e$. Hence $\lambda(e)+c\in B$. For the second kind of
elements, fix an edge $g\in F_4$ and consider this path for $g$. It consists
of $g$, a subpath of $X$, and a subpath of $Y$. Since $F_3$ precedes $F_4$,
the two subpaths contain $X_{S_h}$ and $Y_{S_h}$ for every block $S_h$ in
$F_3$. In each of these blocks, we can perform an exchange, independently of
the other blocks. After any such exchanges, the two resulting paths still lead
to the two ends of $g$, and $g$ joins them. Therefore, if we choose some of
the blocks in $F_3$ and an edge $e_k\in T_k$ for each chosen block $S_k$, then
\begin{equation}\label{eq:independent}
       \lambda(g)+c-\sum_{k}d_k(e_k)\in B ,
\end{equation}
where the sum is over the chosen blocks.

\medskip
\noindent\emph{The choice of $\sigma$.} Let $S_h$ be a block in $F_3$. If
$f_h$ joins $\first{X_{S_h}}$ to $\last{Y_{S_h}}$, then every edge $e\in T_h$
has its end on $X$ after that of $f_h$ and its end on $Y$ before that of
$f_h$, so $\tau(e)>\tau(f_h)$. If $f_h$ joins $\last{X_{S_h}}$ to
$\first{Y_{S_h}}$, then $\tau(e)<\tau(f_h)$ for every $e\in T_h$. Choose
$\sigma\in\{1,-1\}$ so that the blocks in $F_3$ for which
$\sigma\bigl(\tau(e)-\tau(f_h)\bigr)$ is positive for all $e\in T_h$ satisfy
$\sum_h|T_h|\ge\eta m/24$. This is possible by \eqref{eq:large}. In the rest
of the proof, we consider only these blocks, and we relabel them in order. By
\eqref{eq:switch}, they satisfy
\begin{equation}\label{eq:sign}
       d_h(e)=\sigma\bigl(\tau(e)-\tau(f_h)\bigr)-2\qquad\text{for all } e\in T_h .
\end{equation}

\medskip
\noindent\emph{The choice of the second elements.}
For each edge $e\in T_h$, we combine the exchange at $e$ with exchanges of the
largest possible decrease, either in all earlier blocks or in all later blocks,
depending on $\sigma$. This will ensure that the resulting elements of
$B-\sigma B$ increase from each block to the next. Let
$D_h=\max_{e\in T_h} d_h(e)$. For each $e\in T_h$, let
\[
 z_h(e)=
 \begin{cases}
 \lambda(g)+c-\displaystyle\sum_{k<h}D_k-d_h(e)&\text{if }\sigma=1,\\[14pt]
 \lambda(g)+c-\displaystyle\sum_{k>h}D_k-d_h(e)&\text{if }\sigma=-1 .
 \end{cases}
\]
By \eqref{eq:independent}, $z_h(e)\in B$. We show that the numbers
\[
                     \lambda(e)+c-\sigma z_h(e)\ \in\ B-\sigma B
\]
are pairwise distinct, where $e$ ranges over all edges in all sets $T_h$. Since
there are $\sum_h|T_h|\ge\eta m/24$ such edges, this proves the claim.

First consider the edges of a single set $T_h$. For $e=x_iy_j\in T_h$, the
number $\lambda(e)+c-\sigma z_h(e)$ depends on $e$ only through
$\lambda(e)+\sigma d_h(e)$. By \eqref{eq:sign} and $\sigma^2=1$,
\[
      \lambda(e)+\sigma d_h(e)=\lambda(e)+\tau(e)-\tau(f_h)-2\sigma=2i-\tau(f_h)-2\sigma .
\]
Since the edges in $T_h$ have distinct ends $x_i$, these numbers are distinct.

Next consider edges in different blocks. We show that the numbers increase
strictly from each block to the next. Let $e\in T_h$ and $e'\in T_{h+1}$. Since
the blocks are parallel, $\lambda(e)<\lambda(e')$, so it suffices to show that
$-\sigma z_h(e)\le-\sigma z_{h+1}(e')$. Since $0\le d_h(e)\le D_h$ and
$0\le d_{h+1}(e')\le D_{h+1}$, we have
\[
 \begin{array}{ll}
 z_h(e)\ \ge\ \lambda(g)+c-\displaystyle\sum_{k\le h}D_k\ \ge\ z_{h+1}(e')
       &\text{if }\sigma=1,\\[16pt]
 z_h(e)\ \le\ \lambda(g)+c-\displaystyle\sum_{k>h}D_k\ \le\ z_{h+1}(e')
       &\text{if }\sigma=-1 .
 \end{array}
\]
In both cases, this is the desired inequality.
\end{proof}

\subsubsection*{Conclusion}

In Case~1, we have $|A|\ge\rho\eta m$. By \eqref{eq:pr} and Claim~\ref{cl:diff},
\[
 |\LL_H(x_0,y_s)|^2\ge|A+B|^2\ge|A|\,|B-B|
      \ge\rho\eta m\cdot\frac{\eta m}{48}\ge\rho^2m^2 .
\]
In Case~2, by \eqref{eq:pr}, Claim~\ref{cl:pairs}, and Claim~\ref{cl:sum},
\[
 |\LL_H(x_0,y_0)|^2\ge|A+B|^2\ge |A|\,|B-\sigma B|
       \ge \rho(\eta m/24)^2\ge\rho^2m^2 .
\]
The last inequalities hold because $\eta^2/48>\rho$ and $(\eta/24)^2>\rho$. In
both cases, this contradicts \eqref{eq:few} and completes the proof of
Lemma~\ref{lem:two}, and with it the proofs of Theorems~\ref{thm:cycle},
\ref{thm:vertices}, and~\ref{thm:path}.\hfill$\square$

\section*{AI statement}
The authors used ChatGPT Astra 6.3 to help develop the proofs and polish the
manuscript. They later used Claude Opus 5.6 to assist with revisions. The
authors provided input and direction at every stage and take full
responsibility for the content of the manuscript.

\section*{Data availability}
The proofs do not depend on any data sets.

\end{document}